\documentclass[11pt]{article}
\usepackage[a4paper,hmargin=27mm,vmargin=25mm]{geometry}
\usepackage[T1]{fontenc}
\usepackage{lmodern}
\usepackage{amssymb,mathtools}
\usepackage{amsthm}
\usepackage{microtype}
\usepackage{xcolor}
\definecolor{refblue}{RGB}{20,68,125}
\usepackage[colorlinks=true,linkcolor=refblue,citecolor=refblue,
  urlcolor=refblue,bookmarksnumbered=true]{hyperref}
\hypersetup{
  pdftitle={Cancellation in ternary M\"obius sums with one small variable},
  pdfauthor={Ziwei Hong},
  pdfkeywords={M\"obius function, exponential sums, short intervals}}
\newtheorem{theorem}{Theorem}[section]
\newtheorem{corollary}[theorem]{Corollary}
\newtheorem{lemma}[theorem]{Lemma}
\theoremstyle{remark}
\newtheorem{remark}[theorem]{Remark}
\numberwithin{equation}{section}
\newcommand{\eps}{\varepsilon}
\newcommand{\Z}{\mathbb Z}
\newcommand{\R}{\mathbb R}
\newcommand{\ee}{\mathtt e}
\newcommand{\ind}{\mathbf 1}
\newcommand{\Sf}{\mathsf S_\mu}
\newcommand{\Data}{\mathbf D}
\newcommand{\uu}{\mathtt u}
\newcommand{\vv}{\mathtt v}
\DeclareMathOperator{\Supp}{Supp}
\newcommand{\Mtheta}{\mathcal M_{\theta}}
\DeclareMathOperator{\lcm}{lcm}

\title{\vspace{-1em}Cancellation in ternary M\"obius sums\\
with one small variable}
\author{Ziwei Hong\\[0.5em]
\small School of Mathematics, Renmin University of China\\
\small School of Mathematics and Statistics, University of New South Wales\\
\small \href{mailto:hongziwei@live.com}{\texttt{hongziwei@live.com}}}
\date{}

\begin{document}
\maketitle
\vspace{-1.5em}

\begin{abstract}
For $1\le H\le N$, let $S_\mu(H,N)$ be the sum of $\mu(n_1n_2n_3)$
over positive integers with $n_1+n_2+n_3=N$ and $n_3\le H$.
Without assuming the generalized Riemann hypothesis (GRH), we prove
that $S_\mu(H,N)=o(NH)$ as $N\to\infty$ whenever
$H/\log\log\log N\to\infty$. For $H=1$, the corresponding
cancellation problem is a variant of Chowla's problem.

For weighted sums with an affine phase, we retain, up to a logarithmic
factor, the exponent $1/2<\theta<1$ in uniform bounds for linear
M\"obius exponential sums. Under GRH for Dirichlet $L$-functions,
this gives $S_\mu(N,N)\ll_\eps N^{7/4+\eps}$ for any $\eps>0$,
improving the exponent $15/8$ of Banks and Shparlinski.
\end{abstract}

\begingroup
\par
\endgroup

\section{Introduction}

For an integer $N\ge3$ and a real number $H$ with $1\le H\le N$,
W.~D.~Banks and I.~E.~Shparlinski \cite[(1.3)]{BS} considered the sum
\begin{equation}\label{eq:ternary}
 S_\mu(H,N)=
 \sum_{\substack{n_1+n_2+n_3=N\\n_3\le H}}
 \mu(n_1n_2n_3),
\end{equation}
where $\mu$ denotes the M\"obius function and the sum is over positive
integers $n_1,n_2,n_3$. Their starting point was the unrestricted
sum $S_\mu(N)=S_\mu(N,N)$, a M\"obius analogue of the sum in the
ternary Goldbach problem \cite[\S2.1]{BS}.

When $H=1$, we have
\begin{equation}\label{eq:binary}
 S_\mu(1,N)=\sum_{n_1+n_2=N-1}\mu(n_1n_2)
 =\sum_{\substack{1\le n\le N-2\\\gcd(n,N-1)=1}}
 \mu(n)\mu(N-1-n).
\end{equation}
As Banks and Shparlinski \cite[\S7.6]{BS} observed, obtaining
cancellation in \eqref{eq:binary} is a variant of Chowla's problem.
This led them to seek nontrivial bounds for \eqref{eq:ternary} with
$H$ as small as possible \cite[\S1.2]{BS}. They proved in
\cite[\S7.6]{BS} that for any fixed $C,\eps>0$,
\begin{equation}\label{eq:BS-initial}
 S_\mu(H,N)\ll_{C,\eps} NH(\log N)^{-C}
 \qquad \bigl(\exp((\log N)^\eps)\le H\le N\bigr).
\end{equation}
We show that $H/\log\log\log N\to\infty$ suffices for cancellation
in \eqref{eq:ternary}.

\begin{theorem}\label{thm:small-variable}
Let $N\ge3$ be an integer. For any $C>0$, we have
\begin{equation}\label{eq:small-variable-bound}
 |S_\mu(H,N)|\ll_C
 \begin{cases}
 \displaystyle\frac{NH}{(\log(2H))^C},
      & \log N\le H\le N,\\[8pt]
 \displaystyle\frac{NH}{(\log(2H))^C}
 +N\log\!\left(\frac{\log(2\log N)}{\log(2H)}\right),
      & 1\le H<\log N.
 \end{cases}
\end{equation}
\end{theorem}

\begin{samepage}
\begin{corollary}\label{cor:triple-log}
Let $1\le H=H(N)\le N$. If $H/\log\log\log N\to\infty$ as
$N\to\infty$, then
\begin{equation}\label{eq:triple-log-cancellation}
 S_\mu(H,N)=o(NH).
\end{equation}
\end{corollary}
\end{samepage}

Taking $C/\eps$ in place of $C$ in the first case of
\eqref{eq:small-variable-bound}, we recover \eqref{eq:BS-initial}
for $H\ge\exp((\log N)^\eps)$ and $N$ sufficiently large. The implied constant in
\eqref{eq:small-variable-bound} need not be effective, owing to
our use of Davenport's theorem.

\subsection{Weighted sums with an affine phase}

Following Banks and Shparlinski \cite[\S1.3, (1.4)]{BS}, we consider
a weighted form of \eqref{eq:ternary}. Let $A,B\ge1$, put
$\mathcal A=[1,A]$ and $\mathcal B=[1,B]$, and let $\mathcal N$
be a finite interval of positive integers. We identify each interval
with the positive integers it contains. Write
\begin{equation}\label{eq:data}
 \Data=(\mathcal A,\mathcal B,\mathcal N,\wp,\uu,\vv,f,g),
\end{equation}
where $\wp$ maps $\Z$ into $\Z$ and $\uu=\{\uu_n\}$ and
$\vv=\{\vv_n\}$ are sequences of complex numbers satisfying
$\|\uu\|_\infty,\|\vv\|_\infty\le1$.
We assume that $f:\mathcal A\to\Z$ and $g:\mathcal B\to\Z$ are
injective on
\[
 \mathcal A_{\uu}=\mathcal A\cap\Supp(\uu),
 \qquad
 \mathcal B_{\vv}=\mathcal B\cap\Supp(\vv),
\]
respectively. For $M\in\Z$, let
\begin{equation}\label{eq:general-sum}
 \Sf(\Data;M)=
 \sum_{\substack{n_1\in\mathcal A,\ n_2\in\mathcal B,\ n_3\in\mathcal N\\
 f(n_1)+g(n_2)+\wp(n_3)=M}}
 \uu_{n_1}\vv_{n_2}\mu(n_1n_2n_3).
\end{equation}
Taking $A=B=M=N$, $\mathcal N=[1,H]$, $\uu_n=\vv_n=1$ and
$f(n)=g(n)=\wp(n)=n$ in \eqref{eq:general-sum}, we recover
\eqref{eq:ternary}.

Write $\ee(t)=\exp(2\pi i t)$ and, for $\theta>1/2$, put
\begin{equation}\label{eq:Mtheta}
 \Mtheta=
 \sup_{Y\ge1}\ Y^{-\theta}
 \sup_{\alpha\in\R}
 \left|\sum_{n\le Y}\mu(n)\ee(\alpha n)\right|.
\end{equation}
For affine $\wp$, the exponent $\theta$ in \eqref{eq:Mtheta}
carries over to \eqref{eq:general-sum}.

\begin{theorem}\label{thm:transfer}
Let $1/2<\theta<1$ and suppose that $\Mtheta<\infty$.
Let $\Data$ be given by \eqref{eq:data} with $\mathcal N=[1,N]$
and $\wp(n)=\ell n+\kappa$, $\ell,\kappa\in\Z$. Then for
$A,B,N\ge1$ and $M\in\Z$, we have
\begin{equation}\label{eq:transfer-bound}
 |\Sf(\Data;M)|
 \ll_\theta
 \Mtheta\sqrt{AB}\,N^\theta
 \log\bigl(2\min\{A,B\}\bigr).
\end{equation}
\end{theorem}

Assuming the generalized Riemann hypothesis (GRH) for all Dirichlet
$L$-functions, R.~C.~Baker and G.~Harman \cite{BH} showed that for
any $\eta>0$,
\begin{equation}\label{eq:GRH-input}
 \sup_{\alpha\in\R}
 \left|\sum_{n\le Y}\mu(n)\ee(\alpha n)\right|
 \ll_\eta Y^{3/4+\eta}
 \qquad(Y\ge1).
\end{equation}
See also W.~Zhang \cite{Zhang}. Combining \eqref{eq:GRH-input}
with Theorem~\ref{thm:transfer} gives the following result.

\begin{corollary}\label{cor:GRH}
Assume GRH. Let $N\ge3$ be an integer and $1\le H\le N$. Then for
any $\eta>0$, we have
\begin{equation}\label{eq:GRH-H}
 S_\mu(H,N)\ll_\eta
 NH^{3/4+\eta}\log(2N).
\end{equation}
In particular, for every $\eps>0$,
\begin{equation}\label{eq:GRH-N}
 S_\mu(N)\ll_\eps N^{7/4+\eps}.
\end{equation}
\end{corollary}

Under the same hypothesis, Banks and Shparlinski
\cite[Theorem~2.2 and \S7.6]{BS} proved that for
$\exp((\log N)^\eps)\le H\le N$ with $\eps>0$ fixed,
\begin{equation}\label{eq:BS-GRH}
 S_\mu(H,N)\ll NH^{7/8+o(1)},
 \qquad
 S_\mu(N)\ll N^{15/8+o(1)}.
\end{equation}
Thus \eqref{eq:GRH-N} improves the exponent $15/8$ in
\eqref{eq:BS-GRH} to $7/4$. For smaller $H$, the factor $\log(2N)$
in \eqref{eq:GRH-H} affects the range of cancellation.

\begin{corollary}\label{cor:polylog}
Assume GRH. Let $\rho>0$ be fixed and $N\ge3$ be an integer.
If $(\log(2N))^{4+\rho}\le H\le N$, then
\begin{equation}\label{eq:polylog}
 S_\mu(H,N)
 \ll_\rho NH(\log(2N))^{-\rho/8}.
\end{equation}
\end{corollary}

\subsection{Polynomial phases in short intervals}

We now take $\mathcal N=(N,N+H]$ and $\wp\in\Z[X]$.
For $H\ge N^{5/8+\eps}$, Banks and Shparlinski
\cite[Theorem~2.4]{BS} obtained an upper bound of order
$(A+B)H(\log N)^{-C}$ under the size conditions on $A$ and $B$
given below. A recent result of K.~Matom\"aki, M.~Pandey,
J.~Pliego, J.~Ter\"av\"ainen and M.~Wang \cite[Corollary~1.3]{MPPTW}
allows us to replace $5/8$ by $3/5$.

\begin{samepage}
\begin{corollary}\label{cor:short}
Fix $C,\eps>0$, $K_0\ge0$ and a nonnegative integer $\delta$.
Let $N\ge3$ and suppose that
\begin{equation}\label{eq:short-range}
 N^{3/5+\eps}\le H\le N,
 \qquad 1\le A,B\le N^{K_0}.
\end{equation}
Let $\Data$ be as in \eqref{eq:data}, with
$\mathcal N=(N,N+H]$ and $\wp\in\Z[X]$ of degree at most $\delta$.
Then
\begin{equation}\label{eq:short-bound}
 \Sf(\Data;M)
 \ll_{C,\eps,\delta,K_0}
 \sqrt{AB}\,H(\log(2N))^{-C}.
\end{equation}
The estimate is uniform in $M$, the coefficients of $\wp$ and
the choices of $f,g,\uu,\vv$.
\end{corollary}
\end{samepage}

In the original range $H\ge N^{5/8+\eps}$, the factor $\sqrt{AB}$
already follows by multiplying the bound of \cite[Theorem~2.4]{BS},
with $2C$ in place of $C$, by the trivial bound \cite[(1.6)]{BS}
and using $\min\{A,B\}(A+B)\le2AB$. The same argument
applies in \eqref{eq:short-range} upon replacing the exponential
sum estimate in \cite[\S6]{BS} by Lemma~\ref{lem:short-input}. We give a direct
proof in Section~\ref{sec:short-intervals}.

\subsection{Outline of the proofs}

In Theorem~\ref{thm:small-variable}, Davenport's bound for the sum
over $n_3$ saves powers of $\log(2H)$. For small $H$, this may
not offset the factor $\log(2N)$ arising from $\gcd(n_1,n_2)=1$
in Lemma~\ref{lem:J}. Imposing this condition only at primes
$p\le H$ reduces the factor to
$\prod_{p\le H}(1+1/p)\ll\log(2H)$. A common prime divisor $p>H$
of $n_1$ and $n_2$ forces $n_3\equiv N\pmod p$, leaving at most
one choice for $n_3\le H$. This gives \eqref{eq:primes-V} and
accounts for the extra term in \eqref{eq:small-variable-bound}.

Following Banks and Shparlinski \cite[\S4]{BS}, we use
\begin{equation}\label{eq:mobius-product}
 \mu(n_1n_2n_3)=\mu(n_1n_2)\mu(n_3)
 \sum_{d\mid\gcd(n_1n_2,n_3)}\mu(d)
\end{equation}
and orthogonality to separate the sum over $n_3$. For
Theorem~\ref{thm:transfer} we write $n_3=dm$ and remove the
condition $\gcd(m,d)=1$ by \eqref{eq:smooth-identity}. This
retains the saving $d^{-\theta}$ from \eqref{eq:Mtheta}, which
together with $d^{-1/2}$ from Lemma~\ref{lem:J} ensures absolute
convergence for $\theta>1/2$.

For Theorem~\ref{thm:small-variable} and Corollary~\ref{cor:short},
we detect $d\mid n_3$ by additive characters. This preserves the
interval of summation, so we can apply Davenport's theorem
\cite{Davenport} or the estimate of Matom\"aki et al.\ \cite{MPPTW}
uniformly in $d$. Lemma~\ref{lem:divisor-sums} combines these
bounds with the count of multiples of $d$ in the interval.

Finally, Section~\ref{sec:remark-transfer} gives a second proof of
Theorem~\ref{thm:transfer}. Expanding the three coprimality conditions
simultaneously shows which one contributes the logarithm in
\eqref{eq:transfer-bound} and explains the choice of cutoff in
Theorem~\ref{thm:small-variable}.

\subsection{Notation}

Throughout, $p$ denotes a prime, $\tau(n)=\sum_{d\mid n}1$
and $\zeta(s)$ denotes the Riemann zeta function. We denote by $\ind_E$ the indicator of a condition $E$.
We write $r\mid d^\infty$ if every
prime divisor of $r$ divides $d$, allowing arbitrary multiplicities.
All logarithms are natural. Unless otherwise specified, the variables
of summation run over positive integers.

\section{Preliminaries}
\label{sec:divisor-decomposition}

We begin with a decomposition of $\Sf(\Data;M)$ due to Banks and
Shparlinski \cite[\S4]{BS}. Fix $\Data$ as in \eqref{eq:data} and
$M\in\Z$, and write $R=\min\{A,B\}$. For $d\ge1$, let
\begin{equation}\label{eq:Td}
 T_d(\alpha)=\sum_{\substack{n_3\in\mathcal N\\d\mid n_3}}
 \mu(n_3)\ee(\alpha\wp(n_3)).
\end{equation}
We further define
\begin{align}
 I(d)
 &=\int_0^1\ee(-\alpha M)
 \sum_{\substack{n_1\le A,\ n_2\le B\\d\mid n_1n_2}}
 \uu_{n_1}\vv_{n_2}\mu(n_1n_2)
 \ee\bigl(\alpha f(n_1)+\alpha g(n_2)\bigr)
 T_d(\alpha)\,d\alpha,
 \label{eq:Id}\\
 J(d)
 &=\int_0^1\left|
 \sum_{\substack{n_1\le A,\ n_2\le B\\d\mid n_1n_2}}
 \uu_{n_1}\vv_{n_2}\mu(n_1n_2)
 \ee\bigl(\alpha f(n_1)+\alpha g(n_2)\bigr)
 \right|\,d\alpha.
 \label{eq:Jd}
\end{align}
We suppress the dependence of these sums and integrals on $\Data$ and $M$.

\begin{lemma}\label{lem:decomposition}
With the above notation, we have
\begin{equation}\label{eq:outer-decomposition}
 \Sf(\Data;M)=\sum_{d\ge1}\mu(d)I(d).
\end{equation}
The sum over $d$ is finite. We may restrict it to $d\le N$ if
$\mathcal N=[1,N]$ and to $d\le N+H$ if $\mathcal N=(N,N+H]$.
\end{lemma}

\begin{proof}
Insert \eqref{eq:mobius-product} into \eqref{eq:general-sum} and
interchange the sums to obtain
\begin{equation}\label{eq:interchange}
 \Sf(\Data;M)=\sum_{d\ge1}\mu(d)
 \sum_{\substack{n_1\le A,\ n_2\le B,\ n_3\in\mathcal N\\
 d\mid n_1n_2,\ d\mid n_3\\
 f(n_1)+g(n_2)+\wp(n_3)=M}}
 \uu_{n_1}\vv_{n_2}\mu(n_1n_2)\mu(n_3).
\end{equation}
By orthogonality, the inner sum is $I(d)$ as defined in
\eqref{eq:Td} and \eqref{eq:Id}. The restrictions on $d$ follow
from $d\mid n_3$.
\end{proof}

We next estimate $J(d)$, keeping track of its dependence on $d$ and
$R$.

\begin{lemma}\label{lem:J}
For any squarefree positive integer $d$, we have
\begin{equation}\label{eq:J-bound}
 J(d)\ll
 \sqrt{AB}\,\log(2R)\frac{\tau(d)^2}{\sqrt d},
\end{equation}
where the implied constant is absolute.
\end{lemma}

\begingroup
\setlength{\abovedisplayskip}{8pt plus 2pt minus 6pt}
\setlength{\belowdisplayskip}{8pt plus 2pt minus 6pt}
\setlength{\belowdisplayshortskip}{4pt plus 2pt minus 3pt}
\begin{proof}
Each nonzero term in \eqref{eq:Jd} has $\gcd(n_1,n_2)=1$, so
there is a unique factorization $d=d_1d_2$ with $d_i\mid n_i$.
Following \cite[\S4.2]{BS}, we separate the variables by writing
\begin{equation}\label{eq:pairwise}
 \mu(n_1n_2)=\mu(n_1)\mu(n_2)
 \sum_{e\mid\gcd(n_1,n_2)}\mu(e).
\end{equation}
Put
\[
 F_a(\alpha)=\sum_{\substack{n\le A\\a\mid n}}
 \uu_n\mu(n)\ee(\alpha f(n)),
 \qquad
 G_b(\alpha)=\sum_{\substack{n\le B\\b\mid n}}
 \vv_n\mu(n)\ee(\alpha g(n)).
\]
Since $e\le R$, the triangle inequality gives
\begin{equation}\label{eq:FG-expansion}
 J(d)\le\sum_{d_1d_2=d}\,\sum_{e\le R}
 \int_0^1\bigl|F_{\lcm[d_1,e]}(\alpha)G_{\lcm[d_2,e]}(\alpha)\bigr|\,d\alpha.
\end{equation}
By injectivity on the respective supports and Parseval's identity,
\begin{equation}\label{eq:parseval}
 \int_0^1|F_a(\alpha)|^2\,d\alpha
 =\sum_{\substack{n\le A\\a\mid n}}|\uu_n\mu(n)|^2\le\frac Aa,
 \qquad
 \int_0^1|G_b(\alpha)|^2\,d\alpha\le\frac Bb.
\end{equation}
As $\gcd(d_1,d_2)=1$, we have
\begin{equation}\label{eq:lcm-product}
 \lcm[d_1,e]\lcm[d_2,e]=\frac{de^2}{\gcd(d,e)}.
\end{equation}
Cauchy--Schwarz in \eqref{eq:FG-expansion} now yields
\begin{equation}\label{eq:J-intermediate}
 J(d)\le\frac{\sqrt{AB}\,\tau(d)}{\sqrt d}
 \sum_{e\le R}\frac{\sqrt{\gcd(d,e)}}e.
\end{equation}
The result follows since
\[
 \sum_{e\le R}\frac{\sqrt{\gcd(d,e)}}e
 \le\sum_{k\mid d}\frac1{\sqrt k}\sum_{m\le R/k}\frac1m
 \ll\tau(d)\log(2R).\qedhere
\]
\end{proof}

The next lemma allows us to estimate the sums in \eqref{eq:Td}
without shortening the interval $\mathcal N$.

\begin{lemma}\label{lem:divisor-sums}
Let $\mathcal N=(X,X+H]$, where $X\ge0$ and $H\ge1$. Put $Y=X+H$ and
\begin{equation}\label{eq:uniform-phase}
 \mathcal T=\sup_{\alpha,\beta\in\R}
 \left|\sum_{n\in\mathcal N}\mu(n)
 \ee\bigl(\alpha\wp(n)+\beta n\bigr)\right|.
\end{equation}
Then
\begin{equation}\label{eq:divisor-sums}
 \sum_{d\le Y}\frac{\tau(d)^2}{\sqrt d}\sup_{\alpha\in\R}|T_d(\alpha)|
 \ll H^{3/4}\mathcal T^{1/4}
 +\ind_{X>0}\sqrt Y\,(\log(2Y))^3.
\end{equation}
\end{lemma}

\begin{proof}
By orthogonality,
\begin{equation}\label{eq:additive}
 T_d(\alpha)=\frac1d\sum_{j=0}^{d-1}\sum_{n\in\mathcal N}
 \mu(n)\ee\left(\alpha\wp(n)+\frac{jn}{d}\right).
\end{equation}
Thus $|T_d(\alpha)|\le\mathcal T$. Counting multiples of $d$
in $\mathcal N$ gives the complementary bound $H/d+\ind_{X>0}$.
It follows that
\begin{equation}\label{eq:interpolation}
 |T_d(\alpha)|\le\min\{\mathcal T,H/d\}+\ind_{X>0}
 \le\mathcal T^{1/4}(H/d)^{3/4}+\ind_{X>0}.
\end{equation}
The exponent $3/4$ makes the first term summable with the weight
$\tau(d)^2/\sqrt d$. Indeed,
\begin{equation}\label{eq:tau2}
 \sum_{d\ge1}\frac{\tau(d)^2}{d^{5/4}}\le\zeta(5/4)^4,
 \qquad
 \sum_{d\le Y}\frac{\tau(d)^2}{\sqrt d}\ll\sqrt Y\,(\log(2Y))^3.
\end{equation}
To see this, bound $\tau(d)^2$ by the number of ordered
factorizations $d=abck$ into four positive integers, using
$(j+1)^2\le\binom{j+3}{3}$ at each prime power $p^j$.
For the second bound, summing over $k$ first leaves at most
$2\sqrt Y\sum_{abc\le Y}1/(abc)$. Combining \eqref{eq:interpolation}
and \eqref{eq:tau2} proves \eqref{eq:divisor-sums}.
\end{proof}

Since the bounds for $\mathcal T$ in Sections~\ref{sec:small-variable}
and~\ref{sec:short-intervals} save arbitrary powers of the logarithm,
we can retain just one quarter of the logarithmic exponent in
\eqref{eq:interpolation} and sum over $d$ without a cutoff.
\par\endgroup

\section{Proof of Theorem~\ref{thm:transfer}}

We first remove the coprimality condition that arises when we write
$n_3=dm$ in \eqref{eq:Td}.

\begin{lemma}\label{lem:smooth}
For any positive integers $d$ and $m$, we have
\begin{equation}\label{eq:smooth-identity}
 \mu(m)\ind_{\gcd(m,d)=1}
 =\sum_{\substack{r\mid m\\r\mid d^\infty}}\mu(m/r).
\end{equation}
\end{lemma}

\begin{proof}
Both sides are multiplicative in $m$ and agree at $p^j$ for
$p\nmid d$. For $p\mid d$, the sum on the right is
$\sum_{i=0}^j\mu(p^i)=\ind_{j=0}$.
\end{proof}

The following estimate for $T_d(\alpha)$ is the key to retaining
the exponent $\theta$ in Theorem~\ref{thm:transfer}.

\begin{lemma}\label{lem:scaled}
Let $\theta>1/2$ and suppose that $\Mtheta<\infty$. Let
$\mathcal N=[1,N]$ and $\wp(n)=\ell n+\kappa$, where $N\ge1$ and
$\ell,\kappa\in\Z$. For squarefree $d$, the sum in
\eqref{eq:Td} satisfies
\begin{equation}\label{eq:scaled-bound}
 \sup_{\alpha\in\R}|T_d(\alpha)|
 \le\Mtheta\left(\frac{N}{d}\right)^\theta W_\theta(d),
 \qquad
 W_\theta(d)=\prod_{p\mid d}(1-p^{-\theta})^{-1}.
\end{equation}
\end{lemma}

\begin{proof}
Write $n_3=dm$ in \eqref{eq:Td}. Since
$\mu(dm)=\mu(d)\mu(m)\ind_{\gcd(m,d)=1}$, Lemma~\ref{lem:smooth}
and the substitution $m=ru$ give
\begin{equation}\label{eq:scaled-exact}
 T_d(\alpha)=\mu(d)\ee(\alpha\kappa)
 \sum_{\substack{r\le N/d\\r\mid d^\infty}}
 \sum_{u\le N/(dr)}\mu(u)\ee(\alpha\ell dr u).
\end{equation}
By \eqref{eq:Mtheta}, the inner sum is at most
$\Mtheta(N/(dr))^\theta$ in absolute value. Summing over $r$
gives \eqref{eq:scaled-bound}, since
$\sum_{r\mid d^\infty}r^{-\theta}=W_\theta(d)$.
\end{proof}

\begin{proof}[Proof of Theorem~\ref{thm:transfer}]
We deduce from Lemmas~\ref{lem:decomposition}, \ref{lem:J} and
\ref{lem:scaled} that
\begin{align}
 |\Sf(\Data;M)|
 &\le\sum_{d\le N}|\mu(d)|J(d)
       \sup_\alpha|T_d(\alpha)|\notag\\
 &\ll\Mtheta\sqrt{AB}\,N^\theta\log(2R)
 \sum_{d\ge1}
 \frac{\mu(d)^2\tau(d)^2W_\theta(d)}{d^{\theta+1/2}}.
 \label{eq:convergent-sum}
\end{align}
By multiplicativity, the series on the right of
\eqref{eq:convergent-sum} has the Euler product
\begin{equation}\label{eq:euler-product}
 \prod_p\left(
 1+\frac4{p^{\theta+1/2}(1-p^{-\theta})}
 \right).
\end{equation}
This product converges absolutely since $\theta+1/2>1$.
\end{proof}

\begin{remark}\label{rem:local-factor}
At $\theta=1/2$ the product \eqref{eq:euler-product} diverges,
so this argument does not cover the endpoint.
\end{remark}

\begin{proof}[Proof of Corollary~\ref{cor:GRH}]
For $0<\eta<1/4$, \eqref{eq:GRH-input} gives
$\mathcal M_{3/4+\eta}\ll_\eta1$. Apply Theorem~\ref{thm:transfer}
with $\theta=3/4+\eta$ to the specialization of
\eqref{eq:general-sum} giving \eqref{eq:ternary}, with $H$ as
the length of the third sum. This proves \eqref{eq:GRH-H}.
For $\eta\ge1/4$ use $|S_\mu(H,N)|\le NH$. Taking $H=N$ and
$\eta=\eps/2$ in \eqref{eq:GRH-H} gives \eqref{eq:GRH-N}.
\end{proof}

\begin{proof}[Proof of Corollary~\ref{cor:polylog}]
Take $\eta=\rho/(8(4+\rho))$ in \eqref{eq:GRH-H}. Since
$H\ge(\log(2N))^{4+\rho}$, we obtain
\[
 \frac{|S_\mu(H,N)|}{NH}\ll_\rho
 H^{-1/4+\eta}\log(2N)\le(\log(2N))^{-\rho/8}.\qedhere
\]
\end{proof}

\begin{remark}
When $\mathcal N=[1,N]$, injectivity gives
$|\Sf(\Data;M)|\le\min\{A,B\}N$. For fixed $1/2<\theta<1$ with
$\Mtheta<\infty$, \eqref{eq:transfer-bound} thus gives cancellation
whenever
\[
 \sqrt{\frac{\max\{A,B\}}{\min\{A,B\}}}
 N^{\theta-1}\log\bigl(2\min\{A,B\}\bigr)=o(1).
\]
\end{remark}

\section{Proof of Theorem~\ref{thm:small-variable}}
\label{sec:small-variable}

We return to the sum $S_\mu(H,N)$ defined in \eqref{eq:ternary},
where $N\ge3$ is an integer and $1\le H\le N$. Put
\begin{equation}\label{eq:truncation}
 \mathcal P_H=\prod_{p\le H}p,
 \qquad
 \chi_H(n_1,n_2)=\ind_{\gcd(n_1,n_2,\mathcal P_H)=1},
\end{equation}
where an empty product is understood to be $1$. We consider the sum
\begin{equation}\label{eq:modified-sum}
\begin{split}
 S_\mu^*(H,N)=
 \sum_{\substack{n_1+n_2+n_3=N\\n_3\le H}}
 &\mu(n_1)\mu(n_2)\mu(n_3)\chi_H(n_1,n_2)\\
 &\times\ind_{\gcd(n_1n_2,n_3)=1}.
\end{split}
\end{equation}
In \eqref{eq:modified-sum} we retain the condition
$\gcd(n_1n_2,n_3)=1$ in full and allow $n_1$ and $n_2$ to have
common prime divisors exceeding $H$.

\subsection{The contribution of primes exceeding \texorpdfstring{$H$}{H}}

\begin{lemma}\label{lem:prime-factors}
For $x\ge1$, we have
\begin{equation}\label{eq:prime-product}
 \prod_{p\le x}\left(1+\frac1p\right)\ll\log(2x).
\end{equation}
Moreover, if $x\ge1$, $y\ge2$ and $V$ is a positive integer
satisfying $\log V\le xy$, then
\begin{equation}\label{eq:prime-reciprocal-tail}
 \sum_{\substack{p\mid V\\p>x}}\frac1p
 \ll 1+\log\left(1+\frac{\log y}{\log(2x)}\right).
\end{equation}
Both implied constants are absolute.
\end{lemma}

\begin{proof}
By Mertens' theorem, $\sum_{p\le x}1/p=\log\log(2x)+O(1)$
for $x\ge1$. This gives \eqref{eq:prime-product} on taking
logarithms. For \eqref{eq:prime-reciprocal-tail}, put $z=xy$.
The same estimate gives
\[
 \sum_{x<p\le z}\frac1p
 =\log\!\left(\frac{\log(2z)}{\log(2x)}\right)+O(1)
 =\log\!\left(1+\frac{\log y}{\log(2x)}\right)+O(1).
\]
The remaining primes contribute at most
\[
 \sum_{\substack{p\mid V\\p>z}}\frac1p
 \le\frac{1}{z\log z}\sum_{p\mid V}\log p
 \le\frac{\log V}{z\log z}\ll1.\qedhere
\]
\end{proof}

\begin{lemma}\label{lem:omitted-primes}
For $N\ge3$ and $1\le H\le N$, we have
\begin{equation}\label{eq:omitted-primes}
 S_\mu(H,N)=S_\mu^*(H,N)
 +O\left(N\left[1+\log\left(
 1+\frac{\log(2\log N)}{\log(2H)}\right)\right]\right),
\end{equation}
with an absolute implied constant.
\end{lemma}

\begin{proof}
By \eqref{eq:mobius-product}, \eqref{eq:pairwise} and
\eqref{eq:modified-sum}, a triple contributes to the difference
only if some prime $p>H$ divides both $n_1$ and $n_2$. Put
\begin{equation}\label{eq:V}
 \mathcal C=\{1,\ldots,\min(\lfloor H\rfloor,N-2)\},
 \qquad
 V=\prod_{c\in\mathcal C}(N-c).
\end{equation}
If $n_3=c$ and $p$ divides both $n_1$ and $n_2$, then $p\mid N-c$.
Since $p>H$, the congruence $c\equiv N\pmod p$ has at most one
solution in $\mathcal C$. For this $c$, there are at most $N/p$
choices for $n_1$, each of which determines $n_2$. It follows that
\begin{equation}\label{eq:primes-V}
 |S_\mu^*(H,N)-S_\mu(H,N)|
 \le N\sum_{\substack{p\mid V\\p>H}}\frac1p.
\end{equation}
Since $\log V\le H\log N$, \eqref{eq:omitted-primes} follows
from \eqref{eq:prime-reciprocal-tail} with $x=H$ and $y=2\log N$.
\end{proof}

\subsection{Estimation of the modified sum}

\begin{lemma}\label{lem:modified-sum}
Let $N\ge3$ and $1\le H\le N$. For any $C>0$, we have
\begin{equation}\label{eq:modified-sum-bound}
 S_\mu^*(H,N)\ll_C NH(\log(2H))^{-C}.
\end{equation}
\end{lemma}

\begin{proof}
Write $\mathcal L_H=\log(2H)$. By M\"obius inversion,
\begin{equation}\label{eq:prime-cutoff-expansion}
 \chi_H(n_1,n_2)=
 \sum_{\substack{r\mid\mathcal P_H\\r\mid n_1,\ r\mid n_2}}\mu(r).
\end{equation}
Here $r$ may exceed $H$, although each of its prime factors is
at most $H$.

In \eqref{eq:Td}--\eqref{eq:Jd} take $A=B=M=N$, $\mathcal N=[1,H]$,
$f(n)=g(n)=\wp(n)=n$ and $\uu_n=\vv_n=1$. Denote by $I_H(d)$
and $J_H(d)$ the integrals obtained by replacing $\mu(n_1n_2)$
with $\mu(n_1)\mu(n_2)\chi_H(n_1,n_2)$. As in
Lemma~\ref{lem:decomposition}, we have
\begin{equation}\label{eq:modified-decomposition}
 S_\mu^*(H,N)=\sum_{d\le H}\mu(d)I_H(d).
\end{equation}

For squarefree $d\le H$, every prime dividing $d$ is at most $H$.
Thus if $\chi_H(n_1,n_2)=1$ and $d\mid n_1n_2$, we still have a
unique factorization $d=d_1d_2$ with $d_i\mid n_i$. Using
\eqref{eq:prime-cutoff-expansion} in place of \eqref{eq:pairwise}
and proceeding as in \eqref{eq:FG-expansion}--\eqref{eq:J-intermediate},
we obtain
\begin{align}
 J_H(d)
 &\le N\sum_{d_1d_2=d}\sum_{r\mid\mathcal P_H}
 \frac1{\sqrt{\lcm[d_1,r]\lcm[d_2,r]}}\notag\\
 &=\frac{N\tau(d)}{\sqrt d}
 \sum_{r\mid\mathcal P_H}\frac{\sqrt{\gcd(d,r)}}r.
 \label{eq:modified-J-exact}
\end{align}
Since $d\mid\mathcal P_H$, \eqref{eq:prime-product} gives
\begin{equation}\label{eq:modified-product}
\begin{aligned}
 \sum_{r\mid\mathcal P_H}\frac{\sqrt{\gcd(d,r)}}r
 &=\prod_{\substack{p\le H\\p\nmid d}}\left(1+\frac1p\right)
   \prod_{p\mid d}\left(1+\frac1{\sqrt p}\right)\\
 &\le\prod_{p\le H}\left(1+\frac1p\right)\tau(d)
 \ll\mathcal L_H\tau(d).
\end{aligned}
\end{equation}
Combining \eqref{eq:modified-J-exact} and \eqref{eq:modified-product},
we obtain
\begin{equation}\label{eq:modified-J-bound}
 J_H(d)\ll N\mathcal L_H\frac{\tau(d)^2}{\sqrt d}.
\end{equation}
In particular, when $A=B=N$, the factor $\log(2N)$ in
\eqref{eq:J-bound} is replaced here by $\log(2H)$.

With $X=0$ and $\wp(n)=n$, Davenport's theorem
\cite{Davenport} (see also \cite[(3.1)]{BS}) gives, for any $Q>0$,
\begin{equation}\label{eq:Davenport}
 \mathcal T=\sup_{\beta\in\R}
 \left|\sum_{n\le H}\mu(n)\ee(\beta n)\right|
 \ll_Q H\mathcal L_H^{-Q}.
\end{equation}
Combining \eqref{eq:modified-decomposition} and
\eqref{eq:modified-J-bound} with Lemma~\ref{lem:divisor-sums},
we obtain
\begin{equation}\label{eq:modified-total}
\begin{aligned}
 |S_\mu^*(H,N)|
 &\le\sum_{d\le H}|\mu(d)|J_H(d)\sup_\alpha|T_d(\alpha)|\\
 &\ll N\mathcal L_H H^{3/4}\mathcal T^{1/4}
 \ll_Q NH\mathcal L_H^{1-Q/4}.
\end{aligned}
\end{equation}
Taking $Q=4(C+1)$ proves \eqref{eq:modified-sum-bound}.
\end{proof}

\begin{proof}[Proof of Theorem~\ref{thm:small-variable}]
Put $u=\log(2\log N)/\log(2H)$. Since $(\log(2H))^C\ll_C H$,
we can absorb the $O(N)$ term in \eqref{eq:omitted-primes} into
the bound \eqref{eq:modified-sum-bound}. Thus
\begin{equation}\label{eq:combined-bound}
 |S_\mu(H,N)|\ll_C \frac{NH}{(\log(2H))^C}+N\log(1+u).
\end{equation}
For $H\ge\log N$ we have $u\le1$ and $\log(1+u)\le\log 2$.
For $H<\log N$ we have $u>1$ and $\log(1+u)\le\log u+\log 2$.
Absorbing $N\log 2$ in both cases gives \eqref{eq:small-variable-bound}.
\end{proof}

\begin{proof}[Proof of Corollary~\ref{cor:triple-log}]
For $1\le H<\log N$ we have, as $N\to\infty$,
\[
 \log\!\left(\frac{\log(2\log N)}{\log(2H)}\right)
 \le \log\!\left(\frac{\log(2\log N)}{\log 2}\right)
 =\log\log\log N+O(1).
\]
Hence in both cases of \eqref{eq:small-variable-bound},
\[
 \frac{|S_\mu(H,N)|}{NH}
 \ll_C \frac{1}{(\log(2H))^C}+\frac{\log\log\log N}{H}
 =o(1).\qedhere
\]
\end{proof}

\begin{remark}
The proof of Lemma~\ref{lem:omitted-primes} uses the fact that
every common prime divisor of $n_1$ and $n_2$ divides $N-n_3$.
For general injective functions $f$ and $g$ in
\eqref{eq:general-sum}, the equation $f(n_1)+g(n_2)=M-\wp(n_3)$
need not imply a corresponding congruence for $n_3$.
\end{remark}

\section{Proof of Corollary~\ref{cor:short}}
\label{sec:short-intervals}

We first extend the estimate of Matom\"aki et al.\
\cite[Corollary~1.3]{MPPTW} to the full range \eqref{eq:short-range}.

\begin{lemma}\label{lem:short-input}
Let $Q,\eps>0$ and let $\delta$ be a nonnegative integer.
For $N\ge3$, $N^{3/5+\eps}\le H\le N$ and any real polynomial
$P$ of degree at most $\delta$, we have
\begin{equation}\label{eq:short-input}
 \left|\sum_{N<n\le N+H}\mu(n)\ee(P(n))\right|
 \ll_{Q,\eps,\delta}H(\log(2N))^{-Q}.
\end{equation}
\end{lemma}

\begin{proof}
Put $\eta=\min\{\eps/4,1/40\}$ and $K=N^{3/5+2\eta}$. Divide
$(N,N+H]$ into $m=\lfloor H/K\rfloor$ intervals of equal length
$h=H/m$. Since $H\ge K$, we have $K\le h\le2K$. For each such
interval $(Y,Y+h]$ we have $N\le Y\le2N$, so for sufficiently
large $N$,
\[
 Y^{3/5+\eta}\le K\le h\le2K\le Y^{1-\eta}.
\]
Applying \cite[Corollary~1.3]{MPPTW} on each interval with degree
bound $\max\{\delta,1\}$ and summing gives \eqref{eq:short-input}.
For bounded $N$ the trivial bound suffices.
\end{proof}

\begin{proof}[Proof of Corollary~\ref{cor:short}]
Write $\mathcal L=\log(2N)$. The polynomial $\alpha\wp(n)+\beta n$
in \eqref{eq:uniform-phase} has degree at most $\max\{\delta,1\}$.
Hence Lemma~\ref{lem:short-input} gives
$\mathcal T\ll_{Q,\eps,\delta} H\mathcal L^{-Q}$ for every $Q>0$.
Since $R\le N^{K_0}$, we have $\log(2R)\ll_{K_0}\mathcal L$.
Applying Lemmas~\ref{lem:decomposition}, \ref{lem:J} and
\ref{lem:divisor-sums} with $X=N$ and $Y=N+H\le2N$, we obtain
\begin{equation}\label{eq:short-total}
\begin{aligned}
 |\Sf(\Data;M)|
 &\ll_{K_0}\sqrt{AB}\,\mathcal L
 \sum_{d\le N+H}\frac{\tau(d)^2}{\sqrt d}\sup_\alpha|T_d(\alpha)|\\
 &\ll_{Q,\eps,\delta,K_0}\sqrt{AB}
 \left(H\mathcal L^{1-Q/4}+\sqrt N\,\mathcal L^4\right).
\end{aligned}
\end{equation}
Take $Q=4(C+1)$. The second term is admissible since
\begin{equation}\label{eq:boundary-absorption}
 \frac{\sqrt N\,\mathcal L^4}{H\mathcal L^{-C}}
 \le N^{-1/10-\eps}\mathcal L^{C+4}\ll_{C,\eps}1.
\end{equation}
This proves \eqref{eq:short-bound}.
\end{proof}

\section{Remark of Theorem~\ref{thm:transfer}}
\label{sec:remark-transfer}

We now examine the origin of the factor $\log(2\min\{A,B\})$ in
\eqref{eq:transfer-bound}. We retain the notation and hypotheses of
Theorem~\ref{thm:transfer} and use the identity
\begin{equation}\label{eq:triple-coprimality}
 \mu(n_1n_2n_3)=\mu(n_1)\mu(n_2)\mu(n_3)
 \sum_{r\mid\gcd(n_1,n_2)}\mu(r)
 \sum_{s\mid\gcd(n_1,n_3)}\mu(s)
 \sum_{t\mid\gcd(n_2,n_3)}\mu(t).
\end{equation}
Inserting \eqref{eq:triple-coprimality} into \eqref{eq:general-sum},
we obtain the divisibility conditions
\[
 \lcm[r,s]\mid n_1,\qquad \lcm[r,t]\mid n_2,\qquad \lcm[s,t]\mid n_3.
\]
Only squarefree $r,s,t$ occur. We apply orthogonality to detect
the additive equation and use the Cauchy--Schwarz inequality and
\eqref{eq:parseval} for the first two sums. Estimating the third
sum by Lemma~\ref{lem:scaled} with $d=\lcm[s,t]$, we obtain
\begin{equation}\label{eq:triple-bound}
 |\Sf(\Data;M)|\ll
 \Mtheta\sqrt{AB}\,N^\theta\mathcal D_\theta(R),
\end{equation}
where $R=\min\{A,B\}$ and
\begin{equation}\label{eq:Dtheta}
 \mathcal D_\theta(R)=
 \sum_{\substack{r\le R\\\mu(r)\ne0}}\;
 \sum_{\substack{s,t\ge1\\\mu(s)\mu(t)\ne0}}
 \frac{W_\theta(\lcm[s,t])}
 {\sqrt{\lcm[r,s]\lcm[r,t]}\,\lcm[s,t]^\theta}.
\end{equation}
The summands are nonnegative, so we have extended the sums over
$s,t$ to all squarefree positive integers. We may likewise enlarge
the range of $r$ to all divisors of $\mathcal P_R=\prod_{p\le R}p$.

Put $w_p=(1-p^{-\theta})^{-1}$ and $\delta_p=\ind_{p\le R}$.
The local factor of the enlarged sum is
\begin{equation}\label{eq:local-factor}
 L_p=1+\frac{\delta_p}{p}
 +2w_pp^{-\theta-1/2}+(1+3\delta_p)w_pp^{-\theta-1}.
\end{equation}
Indeed, $p\nmid st$ gives the first two terms. If $p\nmid r$ and
$p$ divides exactly one of $s,t$, we obtain the third term.
The last term accounts for $p\nmid r$ with $p$ dividing both $s$
and $t$, and for the three cases with $p\mid r$ and $p\mid st$.

Restricting the prime factors of $s,t$ to $p\le Z$ with $Z\ge R$
and letting $Z\to\infty$, we deduce that
\begin{equation}\label{eq:product-bound}
\begin{aligned}
 \mathcal D_\theta(R)&\le\prod_p L_p\\
 &\le\prod_{p\le R}\left(1+\frac1p\right)
 \prod_p\left(1+2w_pp^{-\theta-1/2}+4w_pp^{-\theta-1}\right)
 \ll_\theta\log(2R).
\end{aligned}
\end{equation}
Here the second product converges since $\theta>1/2$, and the first
is bounded by \eqref{eq:prime-product}. Together with
\eqref{eq:triple-bound}, this proves \eqref{eq:transfer-bound}.

Thus only $p\mid r$ with $p\nmid st$ contributes a term $1/p$.
This term comes from the condition $\gcd(n_1,n_2)=1$.
For $A=B=N$, restricting this condition to $p\le H$ in
\eqref{eq:prime-cutoff-expansion} replaces the factor $\log(2N)$
in \eqref{eq:J-bound} by $\log(2H)$ in \eqref{eq:modified-J-bound}.

\paragraph{Conflict of interest.}
The author declares no conflict of interest.

\end{document}